\documentclass[12pt]{amsart}
\IfFileExists{lmodern.sty}{%
  \usepackage[T1]{fontenc}
  \usepackage{lmodern}
  \usepackage{microtype}
}{\usepackage[expansion=false]{microtype}}
\usepackage{amsmath,amssymb,mathtools}
\usepackage[margin=1in,top=0.90in,bottom=0.90in]{geometry}
\usepackage[colorlinks=true,linkcolor=blue,citecolor=blue,urlcolor=blue]{hyperref}
\hypersetup{
  pdftitle={Width comparison under circle collapse and the fourth width of Berger spheres},
  pdfsubject={Almgren--Pitts widths of circle bundles and Berger spheres},
  pdfkeywords={volume spectrum, circle collapse, Berger spheres}
}
\numberwithin{equation}{section}
\newtheorem{mainthm}{Theorem}

\newtheorem{theorem}{Theorem}[section]
\newtheorem{proposition}[theorem]{Proposition}
\newtheorem{lemma}[theorem]{Lemma}
\newtheorem{corollary}[theorem]{Corollary}
\theoremstyle{remark}
\newtheorem{remark}[theorem]{Remark}
\newcommand{\Ztwo}{\mathbb Z_2}
\newcommand{\RP}{\mathbb{RP}}
\newcommand{\cZ}{\mathcal Z}
\newcommand{\flatnorm}{\mathcal F}
\newcommand{\FF}{\mathbf F}
\newcommand{\mass}{\mathbf M}
\newcommand{\vol}{\operatorname{Vol}}
\newcommand{\area}{\operatorname{Area}}
\newcommand{\per}{\operatorname{Per}}
\newcommand{\dist}{\operatorname{dist}}
\newcommand{\diver}{\operatorname{div}}
\newcommand{\cur}[1]{\mathopen{[\![}#1\mathclose{]\!]}}
\newcommand{\doi}[1]{\href{https://doi.org/#1}{doi:\,#1}}

\title[Width comparison under circle collapse]{Width comparison under circle collapse and the fourth width of Berger spheres}

\author{M\'arcio Batista}
\author{Anderson Lima}
\address{CPMAT -- Instituto de Matem\'atica, Universidade Federal de Alagoas, Macei\'o, AL, 57072-970, Brazil}
\email{mhbs@mat.ufal.br}
\email{jose.lima@im.ufal.br}

\date{\today}
\subjclass[2020]{Primary 53A10, 49Q05. Secondary 58E12, 53C23.}
\keywords{Volume spectrum, Almgren--Pitts widths, Riemannian submersions, Berger spheres, sets of finite perimeter}
\dedicatory{In memory of Celso Viana}
\begin{document}
\begin{abstract}
Let a principal circle bundle over a closed connected Riemannian surface carry a
connection metric with fiber length \(L\). For each fixed \(p\), we show
that the \(p\)-width of the total space, divided by \(L\), converges to
the \(p\)-width of the base as \(L\) tends to zero, with the base
metric and the connection fixed. The lower bound
follows from fiberwise averaging of sets of finite perimeter and
uniform interpolation preserving the double cover of the parameter
space. For the Berger sphere \(S^3_\tau\), with Hopf fibers of length \(2\pi\tau\), the fourth width is strictly
smaller than \(4\pi^2\tau\) at every positive \(\tau\), although the
ratio tends to one as the Hopf fibers collapse. We also compute the
first four widths in the range \(1/\sqrt3\leq\tau\leq1\).
\end{abstract}
\maketitle

\section{Introduction}

The volume spectrum assigns a sequence of min--max values to the
mass functional on the space of codimension-one cycles. Its
definition uses the powers of a degree-one class on the cycle space.
The Weyl law of Liokumovich, Marques and Neves
\cite[Theorem 1.1, p.~934]{LMN} describes the growth as \(p\) tends
to infinity with the metric fixed. Exact computations at fixed
\(p\) depend on geometric features of the metric and on the
families of cycles that detect those powers. Batista and Lima
computed the first three widths of the round real projective
three-space and obtained bounds for the fifth and ninth widths
\cite[p.~5239]{BL}. Chodosh and Mantoulidis determined the entire
volume spectrum of the round two-sphere
\cite[Theorem 1.4, p.~247]{CM}. Their polynomial sweepouts will also
enter our analysis of the Hopf fibration. Dey's comparison with
the Allen--Cahn spectrum supplies a phase-transition
interpretation of the volume spectrum
\cite[Theorem 1.3, p.~985]{Dey}.

For a Riemannian submersion that is a fiber bundle, Chen and Gaspar
proved that the \(p\)-width of the total space is bounded above by the
\(p\)-width of the base times the largest fiber volume
\cite[Theorem A, pp.~2 and 14]{CG}. They also obtained an isoperimetric
comparison for totally geodesic fibers isometric to a round sphere
\cite[Theorem C, p.~3 and Theorem 3, p.~16]{CG} and used it to
calculate the first three widths of sufficiently collapsed Berger
spheres \cite[Corollary D, pp.~3 and 20--21]{CG}. Isoperimetry
gives a lower bound for the first width by a single bisection.
For arbitrary fixed \(p\), a comparison requires control of
a whole family together with the class that it detects.
In subsequent work, Chen and Gaspar used continuity in the Berger
parameter to find, for every \(p\), a parameter at which the
equatorial sphere has area equal to the \(p\)-width
\cite[Proposition 1, pp.~2 and 5--6]{CGflow}. They also found
parameters where this equality holds with the \(p\)-width
strictly larger than the first width
\cite[Proposition 2 and Corollary 1, pp.~3 and 6--8]{CGflow}.
These results describe coincidences at selected parameters.

Let \(\pi:E\to B\) be a principal circle bundle over a closed connected
Riemannian surface. Fix a connection form \(\vartheta\) normalized by
\(\vartheta(K)=1\), where the fundamental field \(K\) has period \(2\pi\).
For \(\tau>0\), put
\[
g_\tau=\pi^*g_B+\tau^2\vartheta\otimes\vartheta,\qquad L_\tau=2\pi\tau.
\]
We use the Almgren--Pitts widths with \(\Ztwo\) coefficients on the
component of the zero cycle, as specified in Sect.~\ref{sec:prelim}.

\begin{mainthm}\label{thm:collapse}
For every fixed \(p\geq1\),
\[
\lim_{\tau\downarrow0}\frac{\omega_p(E,g_\tau)}{2\pi\tau}
=\omega_p(B,g_B).
\]
\end{mainthm}

The connection and the metric on the base are fixed in this limit.
For the Hopf fibration of \(S^3_\tau\) over \(S^2(1/2)\), and for a
round product, Theorem~\ref{thm:collapse} gives
\begin{align}
\lim_{\tau\downarrow0}\frac{\omega_p(S^3_\tau)}{2\pi\tau}
 &=\pi\lfloor\sqrt p\rfloor, \label{eq:hopflimit}\\
\lim_{s\downarrow0}\frac{\omega_p(S^2(r)\times S^1(s))}{2\pi s}
 &=2\pi r\lfloor\sqrt p\rfloor. \label{eq:productlimit}
\end{align}
For the product, \(r>0\) is fixed. Chen and Gaspar's upper bound on
the Berger sphere is \(2\pi^2\tau\lfloor\sqrt p\rfloor\). The next theorem shows that this bound is strict for \(p = 4\), the first index at
which the width of the base increases.
\begin{mainthm}\label{thm:strict}
For every \(\tau>0\),
\[
\omega_4(S^3_\tau)<4\pi^2\tau.
\]
Moreover,
\(\displaystyle\lim_{\tau\downarrow0}
  \omega_4(S^3_\tau)/(4\pi^2\tau)=1\).
\end{mainthm}

The strict inequality uses a four-parameter family of trace-free
quadratics.
Each maximal
varifold in the lifted family is the sum of two transverse Hopf tori.
If the family were optimal, the min--max theorem of
Marques and Neves \cite[Theorem 3.8, pp.~471--473]{MNindex} would
produce a smooth embedded support among those maximal varifolds.

The area of an equatorial sphere will be denoted by
\[
A(\tau)=4\pi\int_0^1\sqrt{\tau^2+(1-\tau^2)t^2}\,dt.
\]
The following formulas combine the small-fiber result of Chen and
Gaspar with an affine-section sweepout and the half-volume
isoperimetric theorem of Torralbo and Urbano.

We say that a closed embedded minimal surface \(\Sigma\) gives a
multiplicity-one critical realization of \(\omega_p\) if \(|\Sigma|\)
belongs to the critical set of a minimizing sequence of \(p\)-sweepouts.
\begin{corollary}\label{cor:exact}
The following equalities hold:
\begin{align*}
\omega_1(S^3_\tau)=\omega_2(S^3_\tau)=\omega_3(S^3_\tau)
 &=2\pi^2\tau && (0<\tau\leq 1/\pi),\\
\omega_1(S^3_\tau)=\omega_2(S^3_\tau)=\omega_3(S^3_\tau)
 =\omega_4(S^3_\tau)&=A(\tau) && (1/\sqrt3\leq\tau\leq 1).
\end{align*}
The Clifford torus and the equatorial sphere, respectively, give
multiplicity-one critical realizations of the displayed widths.
\end{corollary}

In Section~2, we recall the min--max preliminaries,
including the reduction of parameter spaces due to
Li~\cite{Li}. In Section~3, we prove Theorem~A by
averaging and interpolation. We use standard results
on sets of finite perimeter and functions of bounded
variation from Maggi~\cite{Maggi}, together with the
cubical construction of Marques and Neves~\cite{MNWillmore}
and the concentration-removal strategy of Zhou~\cite{Zhou}.

In Section~4, we prove Theorem~B and Corollary~1.1.
We recover the area formula of Torralbo~\cite{Torralbo}
and use the continuity of the widths under changes of
metric as in Irie, Marques and Neves~\cite{IMN}, together
with the isoperimetric theorem of Torralbo and
Urbano~\cite{TU}. We conclude with a remark on the
isoperimetric threshold discussed by Viana~\cite{Viana}.

\subsection*{Acknowledgements}
The problem studied in this paper arose from conversations between the authors and our dear colleague, the late Celso Viana, during the I Colóquio Alagoano de Análise Geométrica, held in Maragogi, Alagoas, Brazil. We are deeply grateful for the generosity with which he shared his ideas.
 
\section{Preliminaries}\label{sec:prelim}

For a closed connected Riemannian manifold \(M\), let
\(\cZ^0_{\dim M-1}(M;\Ztwo)\) denote the flat component of zero in
the space of integral cycles with \(\Ztwo\) coefficients. Its elements
are the boundaries \(\partial\cur{D}\) of sets of finite perimeter.
We identify sets that agree almost everywhere.
Each cycle has exactly two fillings, \(D\) and \(
M\setminus D
\), by the constancy
theorem in top dimension. The topology on fillings is the \(L^1\)
topology, given by \(\vol(D\triangle D')\). The small isoperimetric
choice for nearby cycles gives local sections of the boundary map.
In particular, the map is a double cover \cite[Proposition 2.1, pp.~988--989]{Dey}. Its class
\(\lambda_M\in H^1(\cZ^0_{\dim M-1}(M;\Ztwo);\Ztwo)\) is the
Almgren generator. Indeed, for a loop in the cycle space the Almgren
sum of the small fillings is the difference of the endpoints of
a lift. This difference equals the fundamental class precisely when
the lift ends at the complement of its starting set. See
\cite[Sects.~2.5--2.6, pp.~940--942, and Lemma 4.3, pp.~953--954]{LMN}.
This description works with \(\Ztwo\) coefficients for nonorientable
manifolds as well.

Every finite triangulated parameter space can be given a cubical
model, as in \cite[p.~469]{MNindex}. In particular, projective
parameter spaces used below are admissible. If \(X\) is a finite
cubical complex, a \(p\)-sweepout is a
flat-continuous map \(\Phi:X\to\cZ^0_{\dim M-1}(M;\Ztwo)\) with
\(\Phi^*(\lambda_M)^p\neq0\). We require that
\[
\lim_{r\downarrow0}\sup_{x\in X,\,y\in M}\|\Phi(x)\|(B_r(y))=0
\]
when taking the infimum
\(\omega_p(M)=\inf_{\Phi}\sup_{x\in X}\mass(\Phi(x))\).
On \(S^2\) and \(S^3\) all codimension-one cycles belong to the
component in this definition. On a manifold with several
components in its cycle space the convention specifies which cycles
are used in the infimum.

Two consequences of the cohomological definition will be used.
A \(p\)-sweepout is a \(q\)-sweepout for \(1\leq q\leq p\), so
\(\omega_q\leq\omega_p\). Also, the domains used in the infimum can be
taken to be cubical subcomplexes of \(I^{2p+1}\). To see the latter,
restrict first to the \(p\)-skeleton. The map in degree \(p\)
cohomology induced by inclusion of the skeleton is injective, by the
relative cellular cohomology sequence. Triangulate and embed that
finite \(p\)-complex piecewise linearly in the interior of \(I^{2p+1}\).
A regular neighborhood retracts onto the embedded complex. The union
of the cubes in a sufficiently fine grid that meet the complex is
contained in that neighborhood and contains the complex, so it too
admits a retraction onto the complex. Composing with the retraction
keeps the same image of the sweepout and preserves the cohomology
condition. This is the argument of Li~\cite{Li}. 
See also \cite[Lemma 2.6, p.~253]{CM}.

For a map on a cubical vertex set with values in cycles, its
\emph{fineness} is the supremum of the masses of differences across
edges. We use the Almgren extension of a map of sufficiently small
fineness. 
For maps from the vertices of a cubical subcomplex of \(I^m\)
into \(\cZ_1^0(B;\Ztwo)\), Theorem 2.11 of \cite[p.~943]{LMN}
gives a mass-continuous extension and bounds the mass distance
between values in a common cell by \(C(B,m)\) times the fineness.
Its image stays in the component
of zero if all vertex values belong to that component. By
\cite[Lemma 2.7, pp.~941--942]{LMN}, the extension has no concentration
of mass.

For the fourth-width argument we use the stronger metric
\(\FF(S,T)=\flatnorm(S-T)+\FF(|S|,|T|)\), where the last term metrizes
weak convergence of varifolds. A \(\FF\)-continuous family on a compact
domain has no concentration of mass
\cite[p.~472]{MNindex}. For such a family in a closed three-manifold,
the width of its flat homotopy class is taken over the
\(\FF\)-continuous maps in that class
\cite[Definition 3.1, p.~470]{MNindex}. 
For a minimizing sequence \(\{\Phi_i\}\) of width \(W\), the critical
set consists of the varifold limits of \(|\Phi_{i_j}(x_j)|\) along
subsequences with \(x_j\in\operatorname{dom}(\Phi_{i_j})\) and
\(\mass(\Phi_{i_j}(x_j))\to W\)
\cite[Definitions 3.3--3.5, p.~471]{MNindex}.
When this width is positive,
any minimizing sequence in the class has a critical varifold with
smooth embedded minimal support
\cite[Theorem 3.8, pp.~471--473]{MNindex}. We use the theorem for a
constant sequence when the family is optimal. Compactness of the
parameter space and \(\FF\)-continuity then identify the critical
set with the varifolds at the parameters of maximal mass.

\section{Comparison under collapse}\label{sec:collapse}

\subsection{Averaging along the fibers}

Let \(\Omega\subset E\) be a set of finite perimeter in \(g_\tau\) and
write \(E_x=\pi^{-1}(x)\). Define for almost every \(x\in B\)
\[
f_\Omega(x)=\frac1{L_\tau}\int_{E_x}\chi_\Omega\,ds_\tau.
\]
The principal action is isometric and its fundamental field has
constant length \(\tau\). A Killing field of constant length
satisfies \(\nabla_KK=-\tfrac12\nabla|K|^2=0\), so the fibers are
geodesic. The submersion has coarea Jacobian one, and
\(\int_E u\,dV_\tau=\int_B\int_{E_x}u\,ds_\tau\,dA_B\).
In particular
\begin{equation}\label{eq:avgcontinuous}
\|f_\Omega-f_{\Omega'}\|_{L^1(B)}
 \leq L_\tau^{-1}\vol_{g_\tau}(\Omega\triangle\Omega'),
 \qquad f_{E\setminus\Omega}=1-f_\Omega.
\end{equation}
For a smooth vector field \(X\) on \(B\), the horizontal part of
\(\diver_{g_\tau}X^H\) is \((\diver_{g_B}X)\circ\pi\).
The vertical part is
\(-\langle X^H,\nabla_{K/\tau}(K/\tau)\rangle=0\).
Testing the distributional derivative of \(f_\Omega\) gives
\[
\left|\int_B f_\Omega\diver_{g_B}X\,dA_B\right|
 =\frac1{L_\tau}\left|\int_\Omega\diver_{g_\tau}X^H\,dV_\tau\right|
 \leq \frac{\per_\tau(\Omega)}{L_\tau}\|X\|_\infty.
\]
Thus \(|Df_\Omega|(B)\leq\per_\tau(\Omega)/L_\tau\).

The vertical slicing formula for sets of finite perimeter
\cite[Chap.~18, pp.~215--228]{Maggi} gives
\[
\int_B\per_{E_x}(\Omega\cap E_x)\,dA_B
 =\int_{\partial^*\Omega}|\langle\nu_\Omega,K/\tau\rangle|
 \,d\mathcal H^2_{g_\tau}\leq\per_\tau(\Omega).
\]
One can obtain the equality in local circle trivializations by
applying one-dimensional BV slicing in the circle variable. In
those coordinates \(dV_\tau=\tau\,d\theta\,dA_B\) and the unit
vertical derivative is \(\tau^{-1}\partial_\theta\). The factors
cancel and the identity is independent of the trivialization.
A circle section with both phases of positive length has perimeter
at least two. Therefore
\begin{equation}\label{eq:two}
2\,\area_B\{0<f_\Omega<1\}\leq\per_\tau(\Omega).
\end{equation}
If \(\per_\tau(\Omega)\leq L_\tau a\), the BV coarea formula
\cite[Chap.~13, pp.~145--156]{Maggi} yields a
level \(t\in(0,1)\) such that \(D=\{f_\Omega>t\}\) satisfies
\(\per_B(D)\leq a\). For any such level,
\begin{equation}\label{eq:rounding}
\|\chi_D-f_\Omega\|_{L^1(B)}
 \leq\area_B\{0<f_\Omega<1\}\leq L_\tau a/2.
\end{equation}
The error estimate is independent of the choice of the level.

\subsection{Discrete paths for nearby fillings}\label{sec:local}

Write \(d(D,D')=\|\chi_D-\chi_{D'}\|_1\) and
\(b(D,D')=\mass(\partial\cur D-\partial\cur{D'})\).
All perimeters and distances in the next two subsections are on \(B\).
The construction in Lemma~\ref{lem:paths} follows the
concentration-removal strategy in Zhou
\cite[Proposition 5.10 and Lemma 5.11, pp.~329--331]{Zhou}.
We give the details for unoriented sets on a surface, with a bound
on the number of interpolation steps that is independent of the
output tolerance in \(L^1\).

\begin{lemma}\label{lem:paths}
Fix \(M_0>0\), an integer \(q\geq1\), and \(\epsilon>0\).
There is an integer \(N=N(M_0,q,\epsilon)\) with the following
property. For every finite-perimeter set \(D\) and \(r>0\) there
is \(s=s(D,r)>0\) such that, given \(q\) sets \(D_i\) with
\(\per(D_i)\leq M_0\) and \(d(D_i,D)<s\), there exist lists of sets
\(D_i^0,\ldots,D_i^N\) satisfying
\begin{align}
 D_i^0=D_i,\qquad D_i^N&=D, \label{eq:pathends}\\
 d(D_i^k,D)<r,\qquad \per(D_i^k)&\leq\per(D_i)+\epsilon, \label{eq:pathperi}\\
 b(D_i^k,D_i^{k+1})&\leq\epsilon, \label{eq:pathjump}\\
 b(D_i^k,D_l^k)&\leq b(D_i,D_l)+\epsilon. \label{eq:pathsynch}
\end{align}
\end{lemma}

\begin{proof}
Fix \(h>0\) with \(6h<\epsilon\). We prove the assertion by
constructing the paths along a subsequence of any sequence of lists
\(D_{j,i}\to D\) in \(L^1\) with the stated perimeter bound. Put
\(\mu_{j,i}=|D\chi_{D_{j,i}}|\) and, after passage to a subsequence,
write \(\mu_{j,i}\rightharpoonup\mu_i\) and
\(\mu=\sum_i\mu_i\). Denote by \(z_1,\ldots,z_b\) the atoms of
\(\mu\) of mass \(>h\). There are at most \(qM_0/h\) of them.

Choose disjoint small coordinate disks about those points. Their
radii tend to zero sufficiently slowly with \(j\) that, for each
\(i\), the masses removed tend to \(\mu_i(\{z_\alpha\})\).
Here is a precise choice. Take positive radii \(R_\ell\downarrow0\)
in each chart such that the circles of radii \(R_\ell/2\) and
\(2R_\ell\), centered at \(z_\alpha\) in chart coordinates, have
zero \(\mu\)-mass. For fixed \(\ell\), weak convergence applies to
both disks. In the \(j\)-th list use \(\ell=\ell(j)\to\infty\) slowly
enough that the convergence errors for these finitely many disks
are \(o(1)\). A disk of radius \(R_{\ell(j)}\) whose center is
within \(R_{\ell(j)}/4\) of \(z_\alpha\) lies between the two disks.
Thus it removes the specified limiting mass.

For fixed \(j\), the measures \(\mu_{j,i}\) have no atoms. In a
coordinate chart, two distinct Euclidean circles meet in at most
two points, so the set of circles charged by
\(\sum_i\mu_{j,i}\) is at most countable. We can choose the centers
in the prescribed neighborhoods to avoid the centers of all
charged circles. For each chosen center the radial distribution of
the sum is then atomless. Partition the radial interval into at
most \(\lceil qM_0/h\rceil+1\) intervals of mass at most \(h\).
Remove the corresponding disks successively, using the same
disks for all \(i\), one center at a time. The circles have
length \(O(R_{\ell(j)})\) because the metric coefficients in the
chosen charts are uniformly bounded. In each intermediate
set the new perimeter on cutting circles is at most their total
length, which is \(o(1)\). The boundary difference of two
consecutive stages is supported in the corresponding annulus
and on its two cutting circles, so its mass is at most \(h+o(1)\).
At any common stage the difference of the two original boundaries
is restricted to the region outside the removed disks, with an
additional contribution at most twice the total length of the
cutting circles. This proves \eqref{eq:pathsynch} up to \(o(1)\) in
this stage.

Call the resulting sets \(F_{j,i}\). They converge to \(D\) in
\(L^1\). Their perimeter measures converge to
\[
\nu_i=\mu_i-\sum_{\alpha=1}^b\mu_i(\{z_\alpha\})\delta_{z_\alpha}.
\]
In fact the boundary pieces added on circles have mass \(o(1)\),
and testing the measures removed from shrinking disks against
continuous functions gives exactly the point masses displayed.
Thus \(\nu=\sum_i\nu_i\) has atoms of mass at most \(h\), and
\(|D\chi_D|\leq\nu_i\) by lower semicontinuity on open sets.

Fix a smooth embedding of \(B\) into some Euclidean space and choose
a linear height \(H\) on its image. For almost every direction
the height separates all atoms of \(\nu\), and the pushforward
of the diffuse part of \(\nu\) is atomless. For the latter
statement, write \(\nu_c\) for the diffuse part and integrate
\((\nu_c\times\nu_c)\{(x,y):H(x)=H(y)\}\) over height directions.
The diagonal has zero product measure. For \(x\neq y\) the
directions in the integrand lie on a great sphere of measure zero.
Fubini's theorem therefore gives zero for almost every direction,
which excludes atoms in \(H_\#\nu_c\).

Since all jumps of the distribution of \(H_\#\nu\) are at most
\(h\), partition the height range by cuts with zero
\(H_\#\nu\)-mass so that each strip has \(\nu\)-mass at most \(3h\).
For example, whenever the remaining mass exceeds \(3h\), take a
cut with accumulated mass in \([h,3h)\). Such cuts exist because
jumps have size at most \(h\) and one can move the cut off any atom.
The process uses at most \(\lceil qM_0/h\rceil+1\) strips.
Use levels outside the range for the two ends. For each interior
cut \(t\), replace it by a regular level \(t_j\to t\) at which
\[
\sum_{i=1}^q\mathcal H^1((F_{j,i}\triangle D)\cap\{H=t_j\})=o(1).
\]
Here sets on a level are taken by their common traces for almost
every level. Indeed, the integral of the sum over a window about
\(t\) is bounded by \(\|\nabla H\|_\infty\sum_i d(F_{j,i},D)\).
Choose windows shrinking slowly enough that this bound divided
by the window length tends to zero. Coarea and Sard's theorem
allow the selection among regular levels with zero perimeter
measure on the level. Because \(\nu\{H=t\}=0\), weak convergence
and a sandwich by fixed neighboring levels show that the limiting
mass in each strip is unaffected by this choice.

At each successive cut replace \(F_{j,i}\) by \(D\) on the entire
sublevel \(U_j\). The new boundary consists of the two restricted
boundaries and the interface, whose mass is \(o(1)\) by the trace
estimate. If \(U\) is the corresponding limiting sublevel, then
\[
\begin{split}
\per\big((D\cap U_j)\cup(F_{j,i}\setminus U_j)\big)
 &\leq \per(D;U_j)+\per(F_{j,i};B\setminus\overline{U_j})+o(1)\\
 &\leq \nu_i(U)+\nu_i(B\setminus\overline U)+o(1)\\
 &=\nu_i(B)+o(1)\leq\per(D_{j,i})+o(1).
\end{split}
\]
The second inequality uses \(|D\chi_D|\leq\nu_i\) and the zero
measure of the limiting cut. Two successive replacements differ
only in one strip and at its two interfaces. The mass of their
boundary difference is therefore at most \(6h+o(1)\), using
\(\nu_i\leq\nu\) and \(|D\chi_D|\leq\nu_i\). At a common stage,
the difference of two boundaries comes from the restriction of
\(\partial\cur{F_{j,i}}-\partial\cur{F_{j,l}}\) to the unswitched
region and from interface errors \(o(1)\). This proves
\eqref{eq:pathsynch}. All sets in both stages tend to \(D\) in
\(L^1\), uniformly over the finitely many steps, because the disks
have total area \(o(1)\) and replacement by \(D\) can only
decrease the \(L^1\)-distance after disk removal.

Set \(J=\lceil qM_0/h\rceil\). There are at most \(J\) disks, each
requiring at most \(J+1\) steps, followed by at most \(J+1\) strip
replacements. We may therefore use \(N=(J+1)^2\), independently
of \(D\) and \(r\), and repeat the last set if necessary.
If the asserted radius \(s(D,r)\) did not exist,
one could choose input lists within \(1/j\) of \(D\) for which no
paths satisfy the conclusion. The construction gives those paths
for all sufficiently large \(j\) in a subsequence, a contradiction.
\end{proof}

\subsection{Uniform interpolation on a double cover}

\begin{proposition}\label{prop:interpolate}
Fix \(a\geq0\), \(m\geq1\), and \(\eta>0\). Set
\(K_a=\{\chi_D:\per_B(D)\leq a\}\subset L^1(B)\).
There is \(\rho>0\), depending only on \(B,a,m,\eta\), with the
following property. Let \(X\) be a finite cubical subcomplex of a
triadic grid in \(I^m\), let \(\widetilde X\to X\) be a double
cover with involution \(\iota\), and suppose
\(f:\widetilde X\to L^1(B;[0,1])\) is continuous with
\[
f(\iota x)=1-f(x),\qquad
\sup_{\widetilde X}\dist(f(x),K_a)<\rho .
\]
There is a mass-continuous map \(\Psi:X\to\cZ_1^0(B;\Ztwo)\)
whose maximal mass is at most \(a+\eta\) and whose pullback
filling cover is isomorphic to \(\widetilde X\to X\).
\end{proposition}

\begin{proof}
We first record two uniformity facts. 
For a fixed output tolerance, the input radius in
Lemma~\ref{lem:paths} can be chosen uniformly for \(\chi_D\in K_a\)
provided we allow the common endpoint to differ from \(D\). For each center \(D_*\) apply the lemma with half that tolerance. 
Cover
\(K_a\) by balls about these centers of radii at most half their
input radii and at most half the output tolerance. Use a finite
subcover, by BV compactness \cite[Chap.~12, pp.~122--144]{Maggi}, and choose
the input radius to be
at most the minimum of half the finitely many input radii. For
a list near \(D\), interpolate to the center \(D_*\) of a ball
containing \(D\). The resulting sets lie within the output
tolerance of \(D\). The paths have a common endpoint, which is
the requirement for the extension below.

Second, on a fixed sublevel of perimeter, a small flat distance
between two boundaries implies small \(d\)-distance between their
fillings up to complement, uniformly. If this failed, BV
compactness would give two limit sets with the same boundary
and with both possible \(d\)-distances bounded away from zero.
Constancy in top dimension excludes this. Let \(V=\area(B)\).
Choose a flat-distance tolerance \(\kappa>0\) so that on the
sublevel \(a+\eta\) the filling distance up to complement is
less than \(V/16\) whenever the boundaries are within \(\kappa\).

We now describe the extension on the original skeletons, one
dimension at a time. The cubical map of
\cite[Appendix C, p.~778]{MNWillmore} has the following property
on a \(d\)-cube: after an additional fixed subdivision, its
vertices map into the discrete lateral boundary of the
\((d+1)\)-dimensional prism or its top. The restriction on the
boundary of the original cube is the nearest-vertex projection
to its old bottom grid. Adjacent vertices map to vertices joined
by a path of at most \(d\) grid edges in the prism boundary
and top. The required additional subdivision depends only on
\(d\). Put the simultaneous paths of Lemma~\ref{lem:paths} on
the lateral boundary, starting at the given values on the
bottom boundary. Choose a triadic depth large enough to refine the old spatial
grid and to have at least \(N\) time edges. Assign the first
\(N\) steps in order along the time direction and repeat the
endpoint thereafter. On each lateral face assign to a refined
spatial vertex the path associated to its nearest old vertex.
An edge in the lateral spatial directions then joins paths
indexed by equal or adjacent old vertices. A time edge stays
on one path. The value on the top
is the common endpoint. In this construction the bound on
fineness on the prism is the old fineness plus \(\epsilon\),
by \eqref{eq:pathjump} and \eqref{eq:pathsynch}. The \(d\)-cube
extension has fineness at most \(d\) times this bound and
perimeter at most the previous maximum plus \(\epsilon\).

Take \(M_0=a+\eta\). Fix \(\epsilon>0\) sufficiently small
that the recurrence \(e_0=0\), \(e_d=d(e_{d-1}+\epsilon)\)
gives \(e_m\) below the Almgren extension threshold, and
\[
m\epsilon+C(B,m)e_m<\eta,\qquad C(B,m)e_m<\kappa.
\]
The number of path steps on \(d\)-cells depends only on the number
of boundary vertices on the grid already fixed for the
\((d-1)\)-skeleton, on \(M_0\), and on \(\epsilon\).
Hence all refinement depths can be fixed successively for
\(d=1,\ldots,m\) before choosing the input and output radii.
At each stage we use one depth for all original cells of that
dimension. On previously constructed faces we extend vertex
values by the same nearest-vertex projections, so adjacent
cells give the same values on their intersection. Indeed, on nested triadic grids the nearest-vertex projections
compose, since each coarse interval is divided into an odd number of equal subintervals.

Choose tolerances \(r_d\) in reverse dimension order. Start with
\(0<r_m<V/32\). For the \(d\)-cell extension with tolerance \(r_d\)
let \(s_d\) be the uniform input radius from the first uniformity
fact. Take \(r_{d-1}<\min\{r_d,s_d/4\}\). Finally choose
\(\rho>0\) smaller than \(V/64\) and every \(s_d/16\). Subdivide
the original grid of \(X\) so that the lift over each closed
cell is trivial and the oscillation of \(f\) on each lifted
cell is less than \(\rho\). This is possible by local
triviality, compactness, and uniform continuity. The subdivision
depths already specified for the construction are measured
relative to this grid.

At each vertex on one sheet choose a set whose indicator is
within \(\rho\) of \(f\), with perimeter at most \(a\), and use
its complement on the other sheet. On one lift of a
\(d\)-cell choose a reference set in \(K_a\) within \(\rho\) of
\(f\) at a point of that cell. Its indicator is within \(2\rho\)
of \(f\) at every point in the cell. 
Inductively, each value on a previously constructed face is within
\(r_{d-1}+2\rho\) of \(f\) throughout that lifted face.
For \(d=1\) this follows from the vertex choices.
Thus each boundary value is within \(r_{d-1}+4\rho<s_d\)
of the reference. Apply the prism extension on that lift and
use the complements on the other lift. 
Every vertex value on the refined cell is within \(r_d\) of the
reference set, hence within \(r_d+2\rho\) of \(f\) throughout the
lifted cell. Repeating old values under projection preserves the
face estimates.
The estimates on fineness
and perimeter hold after taking boundaries downstairs, since
complementation preserves both modulo \(2\).

Apply the Almgren extension to the final vertex map. Its mass
bound is \(a+m\epsilon+C(B,m)e_m<a+\eta\), and its flat distance
from any vertex value in its fine cell is less than \(\kappa\).
On a lift of that fine cell there is therefore a filling of
the interpolated cycle whose distance from \(f(x)\) is bounded
by \(V/16+r_m+3\rho<V/4\). There is exactly one filling at
distance less than \(V/4\), since the two fillings differ in
\(L^1\) by \(V\). This selection is continuous. For a convergent
sequence of parameters, any subsequential \(L^1\) limit of
the selected fillings exists after passage to a subsequence
by BV compactness. It fills the limiting cycle and has distance
at most \(V/16+r_m+3\rho\) from the limiting \(f\). Uniqueness
then identifies it with the selected filling there. Finally,
the selections over the two sheets are complements by uniqueness.
They identify the original cover with the pullback filling cover.
\end{proof}

\begin{proof}[Proof of Theorem~\ref{thm:collapse}]
Theorem A of \cite[pp.~2 and 14]{CG} gives the upper bound
\(L_\tau\omega_p(B)\). Here is the argument on the zero component,
which also applies to a nonorientable base. For a set \(D\subset B\)
of finite perimeter, the boundary of the saturated set
\(\pi^{-1}(D)\) has perimeter \(L_\tau\per_B(D)\), by disintegration
of the perimeter measure along the fibers in bundle charts. This
can also be seen by differentiating \(\chi_D\circ\pi\) in a
trivialization. Its derivative is horizontal, with total variation
the product of \(|D\chi_D|\) and the fiber arclength. The map on
fillings is \(L_\tau\)-Lipschitz in \(L^1\) and commutes with
complementation. It therefore descends to a flat-continuous map on
boundaries and preserves the class of the filling cover. For any
point \(e\in E\), its ball of radius \(r\) projects into
\(B_r(\pi(e))\), so the mass of a lifted cycle in that ball is at most
\(L_\tau\) times the mass of the base cycle in \(B_r(\pi(e))\).
Thus the lift of an admissible family is admissible and has maximal
mass multiplied by \(L_\tau\). This is the boundary-set form of the
lifting argument in \cite[Proposition 2, pp.~12--14]{CG}.

Let \(a>\liminf_{\tau\downarrow0}\omega_p(E,g_\tau)/L_\tau\).
Along a sequence \(\tau_j\downarrow0\), choose \(p\)-sweepouts
\(\Phi_j\) of mass at most \(L_{\tau_j}a\), with domains in
\(I^{2p+1}\). On the pullback filling cover of each domain
average the chosen filling along the fibers. The resulting maps
are continuous and equivariant by \eqref{eq:avgcontinuous}.
Their images have distance at most \(L_{\tau_j}a/2\) from \(K_a\)
by \eqref{eq:rounding}. Fix \(\eta>0\). For all sufficiently
large \(j\), Proposition~\ref{prop:interpolate} gives a family
in \(B\) of mass at most \(a+\eta\) with the same pullback
cover. 
Writing \(\Psi_j\) for this family, we have
\[
\Psi_j^*\lambda_B=\Phi_j^*\lambda_E,\qquad
\Psi_j^*(\lambda_B^p)=\Phi_j^*(\lambda_E^p)\neq0.
\]
Since \(\Psi_j\) is mass-continuous, it has no concentration of
mass. Thus \(\omega_p(B)\leq a+\eta\).
Let \(\eta\downarrow0\) and then let \(a\) decrease to the
\(\liminf\). This proves the lower bound and the claimed limit.

Equations \eqref{eq:hopflimit} and \eqref{eq:productlimit}
follow by rescaling the round-sphere computation
\(\omega_p(S^2(1))=2\pi\lfloor\sqrt p\rfloor\) from
\cite[Theorem 1.4, p.~247]{CM}.
\end{proof}

\begin{remark}
For a fixed \(\tau>0\), the Weyl law gives growth of order
\(p^{1/3}\) in the total space and \(p^{1/2}\) in the base
\cite[Theorem 1.1, p.~934]{LMN}, in the Hopf example, where all codimension-one cycles lie in
the component of zero. Thus a positive lower comparison factor
independent of \(p\) at fixed \(\tau\) cannot hold in general.
In particular the order of limits in Theorem~\ref{thm:collapse}
is essential.
\end{remark}

\section{Widths of Berger spheres}\label{sec:berger}

Write \(g_1\) for the unit round metric on \(S^3\subset\mathbb C^2\)
and \(Jx=ix\). We use the metrics
\begin{equation}\label{eq:metric}
g_\tau(U,W)=g_1(U,W)+(\tau^2-1)g_1(U,Jx)g_1(W,Jx),
\qquad \tau>0.
\end{equation}
The Hopf map is a Riemannian submersion onto \(S^2(1/2)\), and
its fibers are geodesics of length \(2\pi\tau\)
\cite[Sect.~6.1, p.~20]{CG}. In particular, for a smooth curve
\(\gamma\) in the base, the inverse image has area
\(2\pi\tau\,\operatorname{length}(\gamma)\). To verify this, use
a horizontal lift of a unit tangent to \(\gamma\) and the unit
vertical vector as an orthonormal frame. The area disintegrates
as the product of the base arclength and the fiber arclength.

The inverse image of a great circle is a minimal Clifford torus.
In coordinates \((z_1,z_2)\) on \(\mathbb C^2\), the great circle
given by the height zero in the Hopf base has inverse image
\(\{|z_1|=|z_2|=1/\sqrt2\}\). The unitary action covers rotations
of the base. The isometry interchanging \(z_1\) and \(z_2\)
preserves this torus and interchanges its sides. The torus itself
is homogeneous under the independent rotations of \(z_1,z_2\).
Its scalar mean curvature for a chosen side is therefore
constant, and the isometry interchanging the sides reverses its
sign. Hence it is minimal. Its area is
\begin{equation}\label{eq:torusarea}
(2\pi\tau)\pi=2\pi^2\tau.
\end{equation}
The two sides have equal volume by the same isometry. More
generally, the inverse image of any smooth curve has the
mean curvature trace of the base curve in the lifted normal
direction. Indeed, the vertical diagonal term is zero and the
horizontal diagonal term projects to the geodesic curvature.

\subsection{Trace-free quadratics and the fourth width}

Let \(\mathcal Q\) be the five-dimensional vector space of
homogeneous harmonic quadratics in \(\mathbb R^3\):
\[
Q_A(x)=x^{\mathsf T}Ax,\qquad A=A^{\mathsf T},\qquad
\operatorname{tr}A=0.
\]
For each nonzero \(A\) set
\(D_A=\{x\in S^2(1/2):Q_A(x)<0\}\).
The zero set of \(Q_A\) has area zero. In fact, if \(A\) has full
rank, the differential of \(Q_A\) on the sphere cannot vanish at
a zero. A critical point on the sphere satisfies \(Ax=\lambda x\),
and \(Q_A(x)=0\) then gives \(\lambda=0\). If \(A\) is singular,
it has eigenvalues \(\lambda,-\lambda,0\), with \(\lambda>0\),
so its equation factors into two real linear equations. In this
case the zero set consists of two distinct great circles meeting
at two points. At every regular zero the sign changes. Thus the
mass measure of \(\partial\cur{D_A}\) is the length measure on the
nodal set, with multiplicity one away from the two crossing points
in the singular case.

The map on the unit coefficient sphere \(S(\mathcal Q)\) defined
by \(A\mapsto D_A\) is continuous in \(L^1\), by dominated
convergence off the zero set of the limiting quadratic.
Moreover \(D_{-A}=S^2(1/2)\setminus D_A\) up to a null set.
The same conclusions hold for the inverse images under \(\pi\),
by volume disintegration. We obtain a family
\begin{equation}\label{eq:quadfamily}
\Phi_\tau:\RP^4\longrightarrow\cZ_2(S^3;\Ztwo),
\qquad
\Phi_\tau([A])=\partial\cur{\pi^{-1}(D_A)}.
\end{equation}
The pullback filling cover is the antipodal cover \(S^4\to\RP^4\).
Indeed, the map from that sphere to the pullback cover assigns to
\(A\) its prescribed filling and assigns the other filling to
\(-A\). Thus the degree-one class pulls back to the generator of
\(H^1(\RP^4;\Ztwo)\), whose fourth power is nonzero. This is the
projectivization argument used for polynomial sweepouts in
\cite[Proposition D.1, p.~337]{CM}.

For completeness, use the spherical Crofton formula in the form
\[
\operatorname{length}(\Gamma)
 =\frac{\pi}{2}\int\#(\Gamma\cap C)\,d\mu(C)
\]
on \(S^2(1/2)\), where \(\mu\) is invariant probability on the
space of great circles. The factor follows by testing the formula
on one great circle, of length \(\pi\), whose intersection count
with a generic great circle is two. Equivalently, the invariant
integral of the intersection count is a constant multiple of
arclength by the area formula on the incidence set. This is the
Crofton calculation used in the proof of
\cite[Proposition D.1, p.~337]{CM}. The restriction of \(Q_A\)
to any great circle is a trigonometric polynomial of the form
\[
a+b\cos(2\theta)+c\sin(2\theta).
\]
Unless it is identically zero it has at most four distinct zeros.
The exceptional circles have invariant measure zero, since a
plane contained in the quadratic cone would contribute a linear
factor to \(Q_A\), and there are at most two such planes.
Hence,
\begin{equation}\label{eq:crofton}
\operatorname{length}(\{Q_A=0\})\leq 2\pi .
\end{equation}
If \(A\) has full rank, it has both signs because its trace is
zero. Two of its eigenvalues have the same sign. Their span is
a plane on which the restriction is definite. An open set of
nearby planes is also definite and contributes zero intersection
count. This makes \eqref{eq:crofton} strict. In the rank-two
case the two great circles have total length \(2\pi\). Thus the
maximal mass of \(\Phi_\tau\) is \(4\pi^2\tau\), and it is
attained precisely in the rank-two case. The corresponding
varifold is the sum of two transverse Hopf tori, each with
multiplicity one.

We check continuity in \(\FF\), which is needed to use the
min--max theorem for the family itself. Flat continuity already
follows from continuity of its fillings in \(L^1\). Let \(A_j\)
converge to \(A\) on the unit coefficient sphere. The implicit
function theorem gives smooth local convergence of the nodal
curves away from singular points of the limit. There is also a
uniform local length estimate. A great circle with a uniformly
distributed unit normal \(u\) meets the closed disk of radius
\(0<r<\pi/4\) centered at \(x\) if and only if
\(\lvert\langle u,2x\rangle\rvert\leq\sin(2r)\). This event has
probability \(\sin(2r)\) because the height of a uniform point on
the unit two-sphere is uniform on \([-1,1]\). Applying Crofton to
the portion of a nodal set in the disk gives length at most
\(2\pi\sin(2r)\), independently of \(A_j\). The finitely many
singular points of the limit therefore contribute arbitrarily
little mass, and the base nodal varifolds converge weakly.

The inverse image operation on these varifolds preserves weak
convergence. For a continuous test on unoriented tangent planes
of \(S^3_\tau\), integrate the test along the fiber on the plane
spanned by the vertical tangent and the horizontal lift of a
given unoriented base line. The result is a continuous function
on the base bundle of unoriented lines. Testing against that
function gives exactly the integral on the lifted varifold. This
proves \(\FF\)-continuity of \eqref{eq:quadfamily}. It also shows
that the area of the lift of the singular nodal set is the sum of
the two torus areas, since the intersection fibers have zero
two-dimensional measure.

\begin{proof}[Proof of Theorem~\ref{thm:strict}]
Let \(\Pi_\tau\) be the class of \(\FF\)-continuous maps
flat-homotopic to \(\Phi_\tau\), and denote its width by
\(\mathbf{L}(\Pi_\tau)\). Each such map detects
\(\lambda_{S^3}^4\) by homotopy invariance and has no
concentration of mass. Thus
\[
\omega_4(S^3_\tau)
\leq \mathbf{L}(\Pi_\tau)
\leq \max_{[A]\in\RP^4}\mass(\Phi_\tau([A]))
=4\pi^2\tau.
\]
Suppose that \(\omega_4(S^3_\tau)=4\pi^2\tau\).
Then \(\mathbf{L}(\Pi_\tau)=4\pi^2\tau>0\).
The constant sequence
with value \(\Phi_\tau\) is therefore a minimizing sequence in
that class. Its critical set consists exactly of the varifolds
of maximal mass described above. Each has a transverse crossing
along the fibers above the two nodal crossings, and its support
fails to be a smooth embedded surface. This contradicts
\cite[Theorem 3.8, pp.~471--473]{MNindex}. The second assertion
is \eqref{eq:hopflimit} with \(p=4\).
\end{proof}

\subsection{Affine sections and the low widths}

For \(n\in S^3\) and \(-1<h<1\), let
\(\Sigma_{n,h}=\{x\in S^3:\langle n,x\rangle=h\}\).
The round parametrization and the round unit normal are
\[
x=hn+\sqrt{1-h^2}\,y,\qquad
y\in S^2\subset n^\perp,\qquad
N=\frac{n-hx}{\sqrt{1-h^2}}.
\]
Since \(J\) is skew symmetric and \(\langle x,Jx\rangle=0\),
\[
\langle N,Jx\rangle
 =\frac{\langle n,Jx\rangle}{\sqrt{1-h^2}}
 =\langle n,Jy\rangle.
\]
On a round orthonormal tangent frame the induced metric in
\eqref{eq:metric} has matrix \(I+(\tau^2-1)vv^{\mathsf T}\), where
\(|v|^2=|(Jx)^\top|^2=1-\langle N,Jx\rangle^2\).
The determinant is therefore
\(\tau^2+(1-\tau^2)\langle n,Jy\rangle^2\).
The round area density in the \(y\) coordinates is
\((1-h^2)dA_{S^2(1)}\). Since \(-Jn\) is a unit vector in
\(n^\perp\), its height on the round unit two-sphere has area
density \(2\pi\,dt\) on \([-1,1]\). These facts give
\begin{equation}\label{eq:sectionarea}
\area_\tau(\Sigma_{n,h})=(1-h^2)A(\tau).
\end{equation}
For \(0<\tau<1\), integrate using
\[
\int \sqrt{\tau^2+b^2t^2}\,dt
 =\frac{t}{2}\sqrt{\tau^2+b^2t^2}
   +\frac{\tau^2}{2b}\operatorname{arsinh}(bt/\tau),
 \qquad b=\sqrt{1-\tau^2}.
\]
It follows that
\begin{equation}\label{eq:equatorclosed}
A(\tau)=2\pi\left(1+
 \frac{\tau^2}{\sqrt{1-\tau^2}}
 \operatorname{arsinh}\frac{\sqrt{1-\tau^2}}{\tau}\right),
 \qquad A(1)=4\pi .
\end{equation}
The equatorial value agrees with the minimal-sphere area
in \cite[Proposition 2, p.~595]{Torralbo} at
\(\kappa=4\). The section calculation additionally gives the
entire dependence on \(h\).

Use the five-dimensional space of functions
\(x\mapsto a_0+\langle a,x\rangle\) on \(S^3\), with
\((a_0,a)\neq0\). The boundaries of their negative sets define
a family on \(\RP^4\). The two choices of normalized coefficients
over any point give complementary fillings. The fillings are
\(L^1\)-continuous, including at a tangent section, by dominated
convergence. Its filling cover is the antipodal cover and the
family detects \(\lambda_{S^3}^4\). In the interior range
\(|a_0|<|a|\), the sections vary smoothly locally in the
coefficient sphere. At \(|a_0|=|a|\neq0\), their masses tend to
zero by \eqref{eq:sectionarea}. In the exterior range the
boundary is zero. Thus the family is \(\FF\)-continuous and
\begin{equation}\label{eq:affinebound}
\omega_4(S^3_\tau)\leq A(\tau).
\end{equation}
The maximal varifolds of this family are precisely the equatorial
spheres with multiplicity one.

We recall the elementary half-volume bound. For a closed
connected \(M\), let \(I_M(v)\) denote its isoperimetric profile
at volume \(v\). In a \(1\)-sweepout there is a loop on which the
degree-one class is nonzero. The lift of this loop to fillings
starts at some \(D\) and ends at \(M\setminus D\). The volume of
the filling varies continuously and reaches \(\vol(M)/2\).
It follows that
\begin{equation}\label{eq:halfvolume}
\omega_1(M)\geq I_M(\vol(M)/2).
\end{equation}
See also \cite[proof of Corollary D, pp.~20--21]{CG} for the use
of the half-volume comparison on \(S^3_\tau\).

\begin{proof}[Proof of Corollary~\ref{cor:exact}]
For \(0<\tau<1/\pi\), the first three equalities are
\cite[Corollary D, pp.~3 and 20--21]{CG}. At \(\tau=1/\pi\)
they follow by continuity of the widths under \(C^0\) changes
of metric \cite[Lemma 2.1, p.~966]{IMN}. One can verify this
continuity directly along \eqref{eq:metric}. If
\(c^{-1}g_\tau\leq g_{\tau'}\leq c g_\tau\), then the two-dimensional
masses in the two metrics are comparable with factors
\(c^{-1}\) and \(c\), and the admissible families are the same.
One may take \(c\to1\) as \(\tau'\to\tau>0\).

To realize the values by an optimal family also at the endpoint,
use the boundaries of the negative sets of affine linear
functions on the Hopf base \(S^2(1/2)\). There are four coefficients,
so the projective family detects the third power of the
degree-one class. Its circles have length at most \(\pi\), with
equality precisely for great circles, and the lengths tend to
zero at tangent planes. The lifted family is \(\FF\)-continuous
by the area identity for lifts and the same fiber integration of
varifold tests as above. Its maximum is \(2\pi^2\tau\) and its
maximal varifolds are multiplicity-one Clifford tori. The family
is optimal for each of \(p=1,2,3\) in the first regime.

For \(1/\sqrt3\leq\tau<1\), the solution of the isoperimetric
problem by Torralbo and Urbano
\cite[Corollary 1, p.~24 of the authors' manuscript]{TU}
identifies the sphere of zero mean curvature as the minimizing
boundary at half volume. Their parameters satisfy
\(\kappa=4\) and \(4\tau^2/\kappa=\tau^2\) in our notation.
The equator separates the two hemispheres of equal volume,
since the antipodal map is an isometry. The cited isoperimetric
result gives \(I_{S^3_\tau}(\vol(S^3_\tau)/2)=A(\tau)\).
The same holds at \(\tau=1\) by round isoperimetry.
Equations \eqref{eq:halfvolume} and \eqref{eq:affinebound}
and monotonicity in \(p\) now give the four equalities.
In this range the equators are isoperimetric and hence have
constant scalar mean curvature with a chosen side. The antipodal
isometry preserves each equator and interchanges its sides, so
this constant is zero. The maximal equators of the optimal affine
family are multiplicity-one critical varifolds for these widths.
\end{proof}

\begin{remark}
The numerical threshold \(1/2\) stated in Viana
\cite[Remark 5.2, p.~491]{Viana} for the half-volume Clifford
torus cannot hold in the normalization \eqref{eq:metric}.
At \(\tau=1/2\) the equator and the torus both bisect the volume,
and Cauchy--Schwarz gives
\[
A(1/2)\leq4\pi\sqrt{\int_0^1(\tfrac14+\tfrac34t^2)\,dt}
 =2\sqrt2\,\pi<\pi^2
 =\area_{1/2}(T_{\mathrm{Clifford}}).
\]
The small-fiber equalities in Corollary~\ref{cor:exact} use the
range proved in \cite[Corollary D, pp.~20--21]{CG}.
\end{remark}

\section*{Funding}
The first author was partially supported by the Brazilian National Council for Scientific and Technological Development, Brazil [Grants: 402563/2023-9 and 304381/2026-8 to M.B.], and both were partially supported by Coordination for the Improvement of Higher Education Personnel [Finance code - 001].

\section*{Data Availability}
Data availability is not applicable to this article, as no data sets were generated or analyzed in the course of this research.

\section*{Conflict of Interest}
The authors declare that they have no conflict of interest related to this article.

\section*{AI disclosure}

A generative AI tool was used to assist with language editing, organization of the exposition, and discussion and checking of selected calculations. The authors take full responsibility for the mathematical statements, proofs, and references.

\end{document}